\documentclass[11pt,letterpaper]{amsart}
\usepackage[T1]{fontenc}
\usepackage{lmodern,amsmath,amsthm,amssymb,mathtools,microtype}
\AtBeginDocument{\sbox0{\small\(x\)}}
\usepackage[margin=1.05in]{geometry}
\usepackage{xcolor}
\usepackage{tikz}
\usetikzlibrary{patterns.meta}
\usepackage{todonotes}
\usepackage{aliascnt}
\definecolor{paperlink}{RGB}{0,0,114}
\usepackage[colorlinks=true,linkcolor=paperlink,citecolor=paperlink,urlcolor=paperlink,linktoc=all,bookmarksnumbered=true,pdfencoding=auto]{hyperref}
\usepackage[capitalise,noabbrev]{cleveref}
\hypersetup{pdftitle={Dynamics of Sobolev regularity in the critical Kraichnan model with log-Lipschitz transport},pdfauthor={Marco Bagnara and Francesco Grotto},pdfsubject={Passive scalar transport by a critical Gaussian velocity field},pdfkeywords={Kraichnan model, stochastic flow, Sobolev regularity},pdfstartview=Fit}
\newcommand{\R}{\mathbb R}
\newcommand{\dd}{\mathop{}\!\mathrm{d}}
\DeclareSymbolFont{esint}{U}{esint}{m}{n}
\DeclareMathSymbol{\fintop}{\mathop}{esint}{'037}
\newcommand{\fint}{\fintop\nolimits}
\newcommand{\cX}{\mathcal X}
\newcommand{\cS}{\mathcal S}
\newtheorem{theorem}{Theorem}[section]
\newaliascnt{proposition}{theorem}
\newtheorem{proposition}[proposition]{Proposition}
\aliascntresetthe{proposition}
\newaliascnt{lemma}{theorem}
\newtheorem{lemma}[lemma]{Lemma}
\aliascntresetthe{lemma}
\theoremstyle{definition}
\newaliascnt{definition}{theorem}
\newtheorem{definition}[definition]{Definition}
\aliascntresetthe{definition}
\theoremstyle{remark}
\newaliascnt{remark}{theorem}
\newtheorem{remark}[remark]{Remark}
\aliascntresetthe{remark}
\numberwithin{equation}{section}
\newenvironment{abstractnote}[1]
  {\par\addvspace{\medskipamount}\normalfont\Small
   \begin{list}{}{\setlength{\labelwidth}{0pt}%
     \setlength{\leftmargin}{3pc}\setlength{\rightmargin}{\leftmargin}%
     \setlength{\listparindent}{\normalparindent}\setlength{\itemindent}{0pt}%
     \setlength{\parsep}{0pt plus 1pt}}%
   \item[\hskip\labelsep\scshape #1.]\ignorespaces}
  {\end{list}}
\title[Sobolev regularity in the critical Kraichnan model]{Dynamics of Sobolev regularity\\in the critical Kraichnan model\\with log-Lipschitz transport}
\author{Marco Bagnara}
\address{Department of Mathematics, Imperial College London, London, United Kingdom.}
\email{m.bagnara@imperial.ac.uk}
\author{Francesco Grotto}
\address{Dipartimento di Matematica, Universit\`a di Pisa, Pisa, Italy.}
\email{francesco.grotto@unipi.it}
\date{}
\begin{document}
\lefthyphenmin=2\relax
\righthyphenmin=3\relax
\begin{abstract}
We consider a non-diffusive passive scalar advected by Kraichnan's stochastic incompressible velocity field at the critical threshold separating \emph{rough} and \emph{smooth} transport.
In this regime, the spatial covariance of the velocity has a spectrum behaving like $|\xi|^{-d-2}$ at high frequencies, and the associated Brownian field is almost surely locally log-Lipschitz continuous in space.
We investigate the Sobolev regularity of the passive scalar in the mean-square sense.
While the $L^2$ norm is conserved by the underlying volume-preserving flow of homeomorphisms, we show that the sharp Sobolev exponent evolves according to an explicit autonomous ODE with zero as an attracting equilibrium.
More precisely, the dynamics induces a progressive gain of regularity for initial data of negative Sobolev order in $(-d/2,0)$ and a corresponding loss for those of positive order.
Moreover, we identify a sharp upper threshold for Sobolev regularity at every positive time, irrespective of the smoothness of the initial datum.
\end{abstract}
\maketitle

\section{Introduction}

Kraichnan's model for turbulent advection consists in passive scalar transport by an incompressible Gaussian velocity field which is white in time and homogeneous and isotropic in space. It provides a mathematically tractable framework for the study of turbulent mixing, anomalous dissipation and Lagrangian dispersion \cite{Kraichnan1968,MajdaKramer1999,FalkovichGawedzkiVergassola2001}. We consider on $\R^d$, $d\geq2$, the formal Stratonovich equation
\begin{equation}\label{eq:intro-stratonovich}
    \dd\rho+\circ\,\dd W\cdot\nabla\rho=0\,,\qquad \rho_0=f\,,
\end{equation}
where the Brownian vector field has covariance
\begin{equation}\label{eq:intro-covariance}
    \begin{gathered}
        E[W_t(x)\otimes W_s(y)]=(t\wedge s)Q(x-y),\\
        Q(z)=(2\pi)^{-d/2}\int_{\R^d} e^{i\xi \cdot z}\hat Q(\xi)\,\dd\xi,
        \qquad
        \hat Q(\xi)=\langle\xi\rangle^{-(d+2)}P_{\xi}^\perp,
    \end{gathered}
\end{equation}
with $\langle\xi\rangle=(1+|\xi|^2)^{1/2}$ and $P_{\xi}^\perp=\mathrm{Id}-\xi\otimes\xi/|\xi|^2$. This is the critical case $\alpha=1$ of Kraichnan's covariance class $\hat Q_\alpha(\xi)=P_{\xi}^\perp\langle\xi\rangle^{-d-2\alpha}$.

For $\alpha\in(0,1)$, corresponding to the \emph{rough} Kraichnan model, the solution is described by a stochastic flow of Markov kernels~\cite{LeJanRaimond2002} and it exhibits \emph{anomalous dissipation} and \emph{anomalous regularization}~\cite{GaleatiGrottoMaurelli2026,DrivasGaleatiPappalettera2025,Rowan2024,Rowan2025}.
Concerning the latter, it was shown in~\cite{GaleatiGrottoMaurelli2026} (building on ideas in \cite{CoghiMaurelli2026}) that the evolution of negative Sobolev norms contains a coercive term that yields a gain of $1-\alpha$ derivatives. By bootstrapping this argument, it was proved that for $f\in\dot H^{-s}$, $0<s<d/2$ the solution satisfies
\begin{equation*}
    \rho\in L^2(\Omega\times[\delta,T];H^{1-\alpha-\varepsilon})
    \qquad\text{for every } 0<\delta<T,\; \varepsilon>0,
\end{equation*}
and, for $f\in L^2$, the same estimate holds with $\delta=0$.
The study of two-point correlations in~\cite{DrivasGaleatiPappalettera2025} showed that in this case $\rho_t\in L^2(\Omega;H^{1-\alpha-\varepsilon})$ for every $t>0$ and $\varepsilon>0$, the exponent $1-\alpha$ being sharp in the sense that, for every nonzero $f\in L^2$,
\begin{equation*}
    \int_s^t E\|\rho_r\|_{H^{1-\alpha}}^2\,\dd r=\infty
    \qquad\text{for all } 0\le s<t.
\end{equation*}

On the other hand, for $\alpha>1$ the spectral density satisfies $\int_{\R^d}|\xi|^2\operatorname{Tr}\hat Q_\alpha(\xi)\,\dd\xi<\infty$, and the Brownian field generates a differentiable flow of maps.
In this \emph{smooth} regime, an initial datum in $H^1$ retains its regularity in mean square, as it follows from volume preservation and the second moment estimates for the derivative of the inverse flow.
This is consistent with the classical theory of deterministic transport by incompressible Lipschitz vector fields, which preserve $H^r$ regularity for $-1\le r\le1$.
This follows from the bi-Lipschitz property of the flow and duality (see for example~\cite{Danchin2005}).

Thus, even for a nonzero initial datum in $C_c^\infty$, the Sobolev regularity of the passive scalar exhibits a discontinuity at $\alpha=1$.
Indeed, the sharp regularity exponent $1-\alpha$ tends to zero as $\alpha\uparrow1$, whereas at least one full derivative is preserved for every $\alpha>1$.
This naturally raises the question of how the Sobolev regularity of the passive scalar evolves at the critical value $\alpha=1$, which is the question we address in this paper.

The case $\alpha=1$ differs from the smooth Batchelor model, whose velocity structure function is quadratic~\cite{Batchelor1959,CotiZelatiDrivasGvalani2024}.
In fact, the second moment of the spectrum in \eqref{eq:intro-covariance} diverges logarithmically and, as $|x|\to0$,
\begin{equation}\label{eq:intro-structure}
    Q(0)-Q(x)
    =\kappa_d|x|^2\log\frac1{|x|}
    \left((d+1)\mathrm{Id}-2\frac{x\otimes x}{|x|^2}\right)
    +O_d(|x|^2),\quad \frac1{\kappa_d}=2^{d/2}d(d+2)\Gamma(d/2).
\end{equation}
This implies that the root mean square of an increment of $W_t$ over a distance $\ell$ is of order $\ell\sqrt{\log(1/\ell)}$.
In particular, $W$ is almost surely locally log-Lipschitz continuous in space, uniformly on compact time intervals, as follows from \cite[Theorems 2.3.7--2.3.8, (2.43)]{GineNickl2016}.

\begin{lemma}\label{lem:modulus}
There exists a continuous version of $W$ such that for every compact $K\subset\R^d$ and $0<T<\infty$ there is a positive random variable $C_{K,T}\in L^1(\Omega)$ satisfying almost surely
\begin{equation}\label{eq:modulus}
 \sup_{0\le t\le T}|W_t(x)-W_t(y)|
 \le C_{K,T}\,h_0\log(e/h_0)\,,\qquad
 x,y\in K,\quad 0<h_0=|x-y|\le \tfrac12\,.
\end{equation}
\end{lemma}

A result of Luo \cite{Luo2008} ensures that the vector field $W$ generates a stochastic flow of homeomorphisms. We shall show that this flow still has a regularizing effect on initial data of negative Sobolev order, although the Sobolev order approaches zero only asymptotically.
At the same time, positive Sobolev regularity deteriorates, and at every positive time there is an upper bound on the regularity of the solution in mean square, irrespective of the smoothness of the initial datum.

In order to rigorously state our result, let us first move to the It\^o formulation
\begin{equation}\label{eq:ito}
 \dd\rho_t+\nabla\rho_t\cdot\dd W_t
   =\frac{q_0}{2}\Delta\rho_t\,\dd t\,,\qquad \rho_0=f\,,
\end{equation}
where $\frac{q_0}{2}\Delta\rho$ is the Stratonovich-to-It\^o corrector (here $q_0>0$ is defined so that $Q(0)=q_0I$).
We shall consider directly the It\^o formulation from now on. We remark that, despite the corrector, the equation remains non-diffusive. In fact, the transport by the stochastic flow $\Phi$ of $W$, which we define by
\begin{equation}\label{eq:operatorU}
   U_tf \coloneqq f\circ\Phi_{0,t}^{-1}, 
\end{equation}
preserves the $L^2$ norm of an initial datum $f\in L^2$. 

It is convenient to use the usual representation of the noise (Karhunen--Lo\`eve expansion) in terms of an orthonormal basis $(\sigma_k)_k$ of the reproducing kernel Hilbert space of $Q$ consisting of smooth divergence-free vector fields.
We then have
\begin{equation}\label{eq:reproducing}
 \sum_k\sigma_k(x)\otimes\sigma_k(y)=Q(x-y)\,,\qquad x,y\in\R^d\,,
\end{equation}
where the series converges absolutely and uniformly on compact subsets of $\R^d\times\R^d$.
In particular, we can write
\begin{equation*}
 W_t(x)=\sum_k\sigma_k(x)B^k_t\,,
\end{equation*}
where the $B^k$'s are independent standard real Brownian motions, and
the series converges in $L^2$ for each $(t,x)$ because $\sum_k|\sigma_k(x)|^2=\operatorname{Tr}Q(0)<\infty$.

\begin{definition}\label{def:weak}
Let $f\in H^q$ with $-d/2<q\le0$. A solution of order $q$ on $[0,T]$ with initial datum $f$ is a progressively measurable process $\rho\in L^2(\Omega\times[0,T];H^q)$ with continuous paths in $H^{q-2}$ such that almost surely, for every $t\in[0,T]$,
\begin{equation}\label{eq:weak}
 \rho_t=f-\sum_k\int_0^t\sigma_k\cdot\nabla\rho_u\,\dd B^k_u
             +\frac{q_0}{2}\int_0^t\Delta\rho_u\,\dd u
 \qquad\text{in }H^{q-2}\,.
\end{equation}
\end{definition}
The stochastic integral in \eqref{eq:weak} is well defined by \cref{lem:hs} below.

For initial data of negative Sobolev order, composition with the stochastic flow $\Phi$ is in general ill-defined.
We shall extend the transport operators $U_t$ in \eqref{eq:operatorU} by continuity and show that the extension coincides with the unique solution of \eqref{eq:ito} in the sense of \cref{def:weak}.

Set $\cX\coloneq\bigcup_{q>-d/2}H^q$ and, for $t\ge0$ and $-d/2<r\le1$, define
\begin{equation}\label{eq:indices}
 \Psi_t(r)\coloneq\frac{dr e^{-d a_d t}}{d+2r(1-e^{-d a_d t})}\,,\qquad
 a_d\coloneq\frac{d-1}{2^{d/2}d(d+2)\Gamma(d/2)}\,.
\end{equation}

The main result of this paper is the following.

\begin{theorem}\label{thm:main}
The transport operator $U_t$ defined in \eqref{eq:operatorU} extends to $\cX$, continuously from $H^q$ into $L^2(\Omega;H^q)$ for every $-d/2<q\le0$.
For $f\in H^q$ with $-d/2<q\le0$, the process $U_\cdot f$ is the unique solution to \eqref{eq:ito} of order $q$ in the sense of \cref{def:weak} on every finite time interval.

For every $r \in (-d/2,1)$ and $T<\infty$ there exists $C=C(d,r,T)\ge1$ such that for every $f\in\cX$ and $t\in[0,T]$,
\begin{equation}\label{eq:transfer}
 C^{-1}\|f\|_{H^r}^2\le E\bigl[\|U_tf\|_{H^{\Psi_t(r)}}^2\bigr]\le C\|f\|_{H^r}^2\,,
\end{equation}
where both sides are allowed to be infinite. Moreover, for every $t>0$ and nonzero $f\in\cX$,
\begin{equation}\label{eq:ceiling}
 E\bigl[\|U_tf\|_{H^{\Psi_t(1)}}^2\bigr]=\infty.
\end{equation}
In particular, if $f\in H^1$ is nontrivial and $t>0$, then $E\bigl[\|U_tf\|_{H^s}^2\bigr]<\infty$ if and only if $s<\Psi_t(1)$.
\end{theorem}

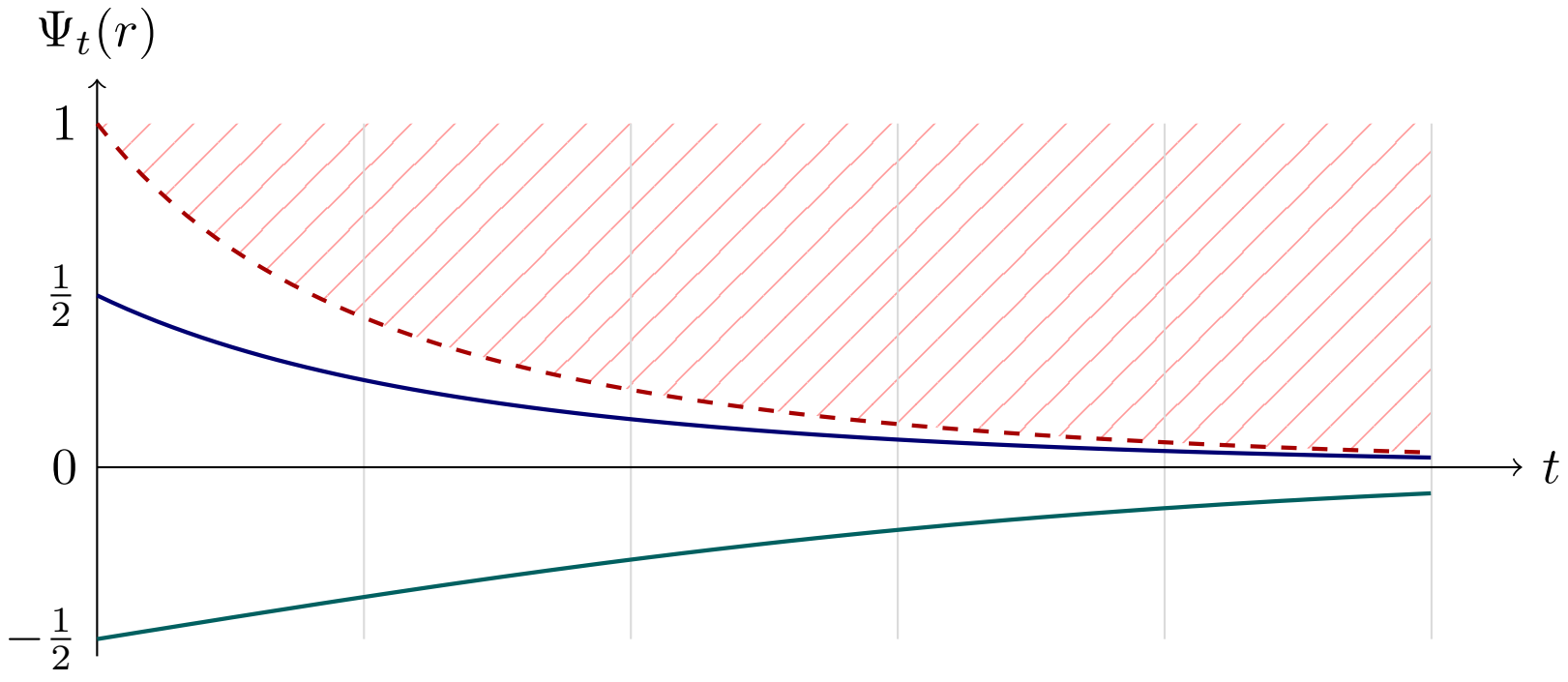
\begin{figure}[htbp]
 \centering
 \begin{tikzpicture}[x=3.65cm,y=2.35cm,font=\small,domain=0:2.5,samples=90]
  \fill[pattern={Lines[distance=6pt,angle=45,line width=0.3pt]},pattern color=red!40]
    (0,1) -- (2.5,1) -- (2.5,{exp(-2.5)/(2-exp(-2.5))})
    -- plot[domain=2.5:0] (\x,{exp(-\x)/(2-exp(-\x))}) -- cycle;
  \foreach \x in {0.5,1,1.5,2,2.5}{
    \draw[black!14] (\x,-0.5) -- (\x,1);
  }
  \draw[->] (0,-0.55) -- (0,1.13) node[above] {$\Psi_t(r)$};
  \draw[->] (0,0) -- (2.67,0) node[right] {$t$};
  \foreach \y/\lab in {-0.5/{-\tfrac12},0/0,0.5/{\tfrac12},1/1}
    \node[left] at (0,\y) {$\lab$};
  \draw[red!65!black,thick,dashed] plot (\x,{exp(-\x)/(2-exp(-\x))});
  \draw[paperlink,thick] plot (\x,{exp(-\x)/(3-exp(-\x))});
  \draw[teal!75!black,thick] plot (\x,{-exp(-\x)/(1+exp(-\x))});
 \end{tikzpicture}
 \caption{Evolution of the Sobolev order $\Psi_t(r)$.
 At positive times the expected squared $H^s$ norm of every nonzero solution is infinite on the dashed curve and throughout the hatched region above it.}
 \label{fig:indices}
\end{figure}

The time-dependent Sobolev index $\Psi_t(r)$ solves the autonomous ODE
\begin{equation}\label{eq:index-ode}
 \Psi'=-a_d\Psi(d+2\Psi)\,,\qquad \Psi_0=r\,.
\end{equation}
The values $-d/2$ and $0$ are equilibria of \eqref{eq:index-ode}.
An initial order $r\in(-d/2,0)$ increases towards zero, while a positive order $r\in(0,1)$ decreases towards zero. See \cref{fig:indices}.
Thus, the transport exhibits both regularization at negative Sobolev orders and loss of regularity at positive Sobolev orders, in the mean-square sense.

Since \eqref{eq:transfer} also holds with infinite values, it determines the sharp Sobolev order of the solution in mean square.
Indeed, if
\begin{equation*}
 r=\sup\bigl\{s\in\R\mid f\in H^s\bigr\}\in\left(-\frac{d}2,1\right)\,,
\end{equation*}
then for every $t\ge0$,
\begin{equation*}
 \sup\bigl\{s\in\R\mid E[\|U_tf\|_{H^s}^2]<\infty\bigr\}=\Psi_t(r)\,,
\end{equation*}
with the supremum attained if and only if $f\in H^r$.

At $r=0$, conservation of the $L^2$ norm gives \eqref{eq:transfer} with $C=1$ for $f\in L^2$.
For $f\in\cX\setminus L^2$, the lower bound in \eqref{eq:transfer} shows that the solution never reaches $L^2$ in mean square, i.e.\ $E[\|U_tf\|_2^2]=\infty$ for every $t\ge0$.

For initial data in $H^1$ the limiting order $\Psi_t(1)$ is never attained at positive times, except for the trivial solution.
In fact, for fixed $0\ne f\in H^1$ the proof of \cref{prop:regularity-barrier} also gives the rate of divergence as the order approaches this threshold,
\begin{equation}\label{eq:rate}
 E\bigl[\|U_tf\|_{H^s}^2\bigr]-\|f\|_2^2
 \simeq_{d,t}\frac{\|\nabla f\|_2^2}{\Psi_t(1)-s}
 \qquad\text{as }s\uparrow\Psi_t(1)\,.
\end{equation}

For deterministic log-Lipschitz transport, estimates with a decreasing regularity index go back to Bahouri and Chemin~\cite{BahouriChemin1994} (see also~\cite{Danchin2005}).
Such estimates allow for a loss of regularity in either time direction.
Here the two-sided estimate \eqref{eq:transfer} reveals a time asymmetry even though the flow is invertible.
Indeed, for $f\in L^2$ we recover $f$ exactly by composing $U_tf$ with $\Phi_{0,t}$.
We cannot, however, apply \eqref{eq:transfer} a second time to this backward evolution, since its initial datum $U_tf$ depends on the same noise increments that drive the flow backwards.\footnote{Randomness alone poses no difficulty. If $f\in L^2(\Omega;H^r(\R^d))$ is independent of the noise increments on $[0,t]$, conditioning on $f$ and averaging yields \eqref{eq:transfer} with $\|f\|_{H^r}^2$ replaced by $E[\|f\|_{H^r}^2]$.}

\begin{remark}\label{rem:tail}
We chose the spectrum in \eqref{eq:intro-covariance} for simplicity, because in that case Luo's flow theorem~\cite{Luo2008} applies directly.
More generally, let $\widehat Q(\xi)=h(|\xi|)P_\xi^\perp$ for a nonnegative measurable function $h$ satisfying
\begin{equation*}
 \int_0^\infty \ell^{d-1}h(\ell)\,\dd\ell<\infty\,,\qquad
 h(\ell)=m\ell^{-d-2}+O(\ell^{-d-2-\delta})\quad\text{as }\ell\to\infty
\end{equation*}
for some $m,\delta>0$. Then one can still prove that \cref{thm:main} holds with $\Psi_t$ replaced by $\Psi_{mt}$ and with constants that may also depend on $h$.
\end{remark}

\subsection*{Overview of the argument}
As in \cite{GaleatiGrottoMaurelli2026,BagnaraGrottoMaurelli2024}, the argument relies on a closed equation for the energy spectrum $e_t(\xi)=E\bigl[|\widehat{\rho_t}(\xi)|^2\bigr]$ (see \cref{lem:energy} below). Writing $c_d=(2\pi)^{-d/2}$, we have for suitable weights $w$
\begin{align}
 \frac{\dd}{\dd t}\int w(\xi)e_t(\xi)\,\dd\xi&=\int Gw(\xi)\,e_t(\xi)\,\dd\xi\,,\notag\\
 Gw(\xi)&\coloneq c_d\int \frac{|P_z^\perp\xi|^2}{\langle z\rangle^{d+2}}\bigl(w(\xi-z)-w(\xi)\bigr)\,\dd z\,.\label{eq:gen}
\end{align}
Since the expected squared $H^r$ norm is the integral of $e_t$ against $w_r(\xi)\coloneq\langle\xi\rangle^{2r}$, 
the problem is reduced to studying the high-frequency asymptotic behavior of the action of $G$ on these weights, that is to asymptotic expansions of integrals.
In~\cite{GaleatiGrottoMaurelli2026,BagnaraGrottoMaurelli2024} this was done by exploiting explicit Mellin transforms.
Here we proceed by a more elementary argument, which we briefly outline.

For fixed $r\in(-d/2,1)$, the high-frequency expansion is (see \cref{lem:symbol})
\begin{equation}\label{eq:log-exp-intro}
   Gw_r(\xi)=2a_d r(d+2r)w_r(\xi)\log\langle\xi\rangle+O(w_r(\xi))
 \qquad\text{as }|\xi|\to\infty\,.
\end{equation}
The logarithmic factor can be explained by a formal application of Taylor's expansion to the difference $w_r(\xi-z)-w_r(\xi)$ about $z=0$ in the subregion $|z|<|\xi|/2$ of the integral in \eqref{eq:gen}.
The linear term integrates to zero since it is odd in $z$, so the dominant term is the quadratic one.
Writing $z=\ell\sigma$ with $\sigma\in\mathbb S^{d-1}$, we see that the quadratic term is $\frac12\ell^2\sigma\cdot D^2w_r(\xi)\sigma$ and it contributes a factor $\ell^2$ to the radial integral. Thus the radial factor diverges logarithmically, since
\begin{equation*}
 \int_0^{|\xi|/2}\frac{\ell^{d+1}}{\langle\ell\rangle^{d+2}}\,\dd\ell
 =\int_1^{|\xi|/2}\frac{\dd\ell}{\ell}+O(1)
 =\log|\xi|+O(1)\,.
\end{equation*}
On the other hand, the angular integration provides the coefficient $2a_d r(d+2r)$ in \eqref{eq:log-exp-intro}.

The crucial observation is now that the elementary identity $\partial_r w_r=2w_r\log\langle\xi\rangle$ suggests letting the Sobolev order vary with time.
We define $\Psi_t(r)$ by \eqref{eq:index-ode} precisely so that the logarithmic terms cancel,
\begin{align*}
 \partial_t w_{\Psi_t(r)}+Gw_{\Psi_t(r)}
 =2\bigl(\partial_t\Psi_t(r)+a_d\Psi_t(r)(d+2\Psi_t(r))\bigr)
 w_{\Psi_t(r)}\log\langle\xi\rangle+O(w_{\Psi_t(r)})=O(w_{\Psi_t(r)})\,.
\end{align*}
In this way, Gr\"onwall's inequality makes $E\bigl[\|\rho_t\|_{H^{\Psi_t(r)}}^2\bigr]$ comparable to $\|f\|_{H^r}^2$, which is \eqref{eq:transfer}.

Let us also briefly address the sharpness of estimates.
At every positive time $t$, the expected squared Sobolev norm is infinite at the limiting order $\Psi_t(1)$, even for smooth nonzero initial data.
This can be explained by examining the contribution of the region $|z|\gg\langle\xi\rangle$ in \eqref{eq:gen} as $r\uparrow1$.
Writing $\ell=|z|$, we have $w_r(\xi-z)\sim\ell^{2r}$ and $\langle\ell\rangle^{-d-2}\sim\ell^{-d-2}$ as $\ell\to\infty$.
Including the radial volume factor $\ell^{d-1}$, we obtain
\begin{equation*}
 \int_{\langle\xi\rangle}^\infty \frac{\ell^{d-1}}{\langle\ell\rangle^{d+2}}\,\ell^{2r}\,\dd\ell
 \simeq_d \int_{\langle\xi\rangle}^\infty \ell^{2r-3}\,\dd\ell
 =\frac{\langle\xi\rangle^{2r-2}}{2(1-r)}\,,\qquad r<1\,.
\end{equation*}
Thus, for fixed $\xi$, the radial integral diverges like $(1-r)^{-1}$ as $r\uparrow1$.
The angular average of $|P_z^\perp\xi|^2$ contributes a factor proportional to $|\xi|^2$, so the numerator becomes
\begin{equation*}
 |\xi|^2\langle\xi\rangle^{2r-2}=w_r(\xi)-\langle\xi\rangle^{2r-2}
 \longrightarrow w_1(\xi)-1\qquad\text{as }r\uparrow1\,.
\end{equation*}
This suggests replacing $w_r$ by $w_r-1$. Moreover, dividing the time-dependent weight $w_{\Psi_t(r)}-1$ by $1-\Psi_t(r)$ produces a time derivative that cancels the singular part of this term.
Applying Gr\"onwall's inequality again gives, uniformly as $r\uparrow1$,
\begin{equation*}
 \frac{E\bigl[\|U_tf\|_{H^{\Psi_t(r)}}^2\bigr]-\|f\|_2^2}{1-\Psi_t(r)}
 \simeq_{d,t}
 \frac{\|f\|_{H^r}^2-\|f\|_2^2}{1-r}\,.
\end{equation*}
For $0\ne f\in H^1$, the right-hand side diverges as $r\uparrow1$, since its numerator converges to $\|\nabla f\|_2^2>0$.
On the other hand, for any fixed $t>0$, the denominator on the left converges to $1-\Psi_t(1)>0$.
Hence the expected squared Sobolev norm must diverge as well, yielding \eqref{eq:ceiling} by monotone convergence.

\subsection*{Notation}
All spatial norms and integrals are taken over $\R^d$ unless otherwise indicated.
We denote by $\cS$ the Schwartz space of smooth functions on $\R^d$ that decay rapidly together with all their derivatives.
We use the unitary Fourier transform
\begin{equation*}
 \widehat f(\xi)=c_d\int e^{-ix\cdot\xi}f(x)\,\dd x\,,
 \qquad c_d=(2\pi)^{-d/2}\,,
\end{equation*}
and denote by $P_N$ the Fourier projection onto the ball $\{|\xi|\le N\}$.

For $r\in\R$, we define the inhomogeneous Sobolev norm by
\begin{equation*}
 \|f\|_{H^r}^2=\int w_r(\xi)|\widehat f(\xi)|^2\,\dd\xi\,,
 \qquad w_r(\xi)=\langle\xi\rangle^{2r}=(1+|\xi|^2)^r\,.
\end{equation*}
When $r=0$, this is the usual $L^2$ norm, which we denote by $\|\cdot\|_2$.

We write $X\lesssim Y$ if $X\le CY$ for some constant $C>0$, and $X\simeq Y$ if the bound holds in both directions.
When needed, we indicate the dependence of the implicit constants by subscripts, as in $X\lesssim_{d,t}Y$.

\section{Stochastic Flow and Energy Estimates}\label{sec:energy}

Fix a filtered probability space $(\Omega,\mathcal F,(\mathcal F_t)_{t\ge0},\mathbb P)$ satisfying the usual conditions and construct $W$ as above. By~\cite[Theorem 1]{Luo2008}, with $\alpha=2$, $a=0$ and $b>0$ chosen to match our normalization, the It\^o equation
\begin{equation*}
 \Phi_{s,t}(x)=x+\sum_k\int_s^t \sigma_k(\Phi_{s,u}(x))\,\dd B^k_u
\end{equation*}
has a unique strong solution which defines a stochastic flow of homeomorphisms.
We first show that this flow preserves Lebesgue measure and that, for every $f\in L^2$, the process $U_\cdot f$ solves \eqref{eq:ito}.

\begin{proposition}\label{prop:flow-solution}
Almost surely, the flow $\Phi$ preserves the Lebesgue measure, i.e.\ for every $0\le s\le t$ and every nonnegative Borel function $g$ on $\R^d$,
\begin{equation}\label{eq:volume}
 \int_{\R^d}g(\Phi_{s,t}(x))\,\dd x
 =\int_{\R^d}g(y)\,\dd y\,.
\end{equation}
In particular, the transport operator $U_t$ defined in \eqref{eq:operatorU} is a linear isometry of $L^2$ for every $t\ge0$.

Moreover, for every $f\in L^2$, the process $U_\cdot f$ has almost surely continuous paths in $L^2$ and is a solution of~\eqref{eq:ito} of order $0$ in the sense of \cref{def:weak} on every finite interval $[0,T]$.
\end{proposition}

\begin{proof}
Let $f\in C_c(\R^d)$. By~\cite[Theorem 3.4]{Luo2008}, $U_tf=f\circ \Phi_{0,t}^{-1}$ satisfies \eqref{eq:weak} after pairing it with any $\phi\in C_c^\infty(\R^d)$, i.e.\
\begin{equation*}
 \langle U_tf-f,\phi\rangle
 =\sum_k\int_0^t\langle U_uf,\sigma_k\cdot\nabla\phi\rangle\,\dd B^k_u
 +\frac{q_0}{2}\int_0^t\langle U_uf,\Delta\phi\rangle\,\dd u\,.
\end{equation*}
The result is stated for $t\in[0,1]$, but clearly extends to any $t\in[0,T]$ by Brownian scaling.

To prove \eqref{eq:volume} for $s=0$, it suffices to show that the integral of $U_tf$ is constant, since a homeomorphism preserves Lebesgue measure if and only if its inverse does. To this end, we would like to take $\phi\equiv1$. Since our test functions must be compactly supported, we proceed by localization. Let $K$ be a closed ball containing the support of $f$ and set
\begin{equation*}
 \tau_R=\inf\bigl\{t\ge0:\max_{x\in K}|\Phi_{0,t}(x)|\ge R\bigr\}\,,\qquad R>\max_{x\in K}|x|\,.
\end{equation*}
For $u\le\tau_R$, the support of $U_uf$ is contained in $\Phi_{0,u}(K)\subset\overline{B_R}$. We take $\phi\in C_c^\infty(\R^d)$ equal to one in a neighbourhood of $\overline{B_R}$, so that both $\nabla\phi$ and $\Delta\phi$ vanish on this support. Hence, stopping the equation at $\tau_R$, we obtain
\begin{equation*}
 \int U_{t\wedge\tau_R}f\,\dd x=\int f\,\dd x\,,\qquad 0\le t\le T\,.
\end{equation*}
By~\cite[Proposition 2.2 and the proof of Theorem 1]{Luo2008}, the map $(t,x)\mapsto\Phi_{0,t}(x)$ is almost surely continuous. In particular, for every $T>0$, the compactness of $[0,T]\times K$ gives
\begin{equation*}
 \sup_{t\in[0,T]}\sup_{x\in K}|\Phi_{0,t}(x)|<\infty
 \qquad\text{almost surely}\,.
\end{equation*}
Thus $\tau_R>T$ for sufficiently large $R$, so that $\tau_R\uparrow\infty$ almost surely as $R\to\infty$. Letting first $R$ and then $T$ tend to infinity gives $\int U_tf\,\dd x=\int f\,\dd x$ almost surely for all $t\ge0$. 

To make the exceptional null set independent of $f$, consider the countable family of bounded open rectangles with rational endpoints.
For each such rectangle $A$, choose nonnegative functions $f_n\in C_c(\R^d)$ increasing to $\mathbf 1_A$.
Applying the above identity to $f_n$ and using monotone convergence, we obtain almost surely
\begin{equation*}
 |\Phi_{0,t}(A)|=|A|\,,\qquad t\ge0\,.
\end{equation*}
By countability, this holds simultaneously for all such rectangles. Together with the empty set, they form a $\pi$-system generating the Borel $\sigma$-algebra.
Hence, by uniqueness of measures, $\Phi_{0,t}^{-1}$, and therefore also $\Phi_{0,t}$, preserves Lebesgue measure.
Finally, \eqref{eq:volume} follows from the flow property $\Phi_{s,t}=\Phi_{0,t}\circ\Phi_{0,s}^{-1}$.

In particular, $U_t$ is an isometry of $L^2$. For $f,\phi\in C_c(\R^d)$, the pairing $\langle U_tf,\phi\rangle=\langle f,\phi\circ \Phi_{0,t}\rangle$ is adapted and continuous in $t$. By density and the isometry, this holds for all $f,\phi\in L^2$. Weak continuity and constancy of the norm then give strong continuity in $L^2$, so that $U_\cdot f$ is progressively measurable.

It remains to show that $U_\cdot f$ solves \eqref{eq:weak} for every $f\in L^2$.
For $f\in C_c(\R^d)$, this follows from the tested identity above by density and continuity in $H^{-2}$.
The general case follows by density, since, by the isometry, \eqref{eq:hs} and Doob's inequality, both sides of \eqref{eq:weak} depend continuously on $f$ from $L^2$ to $L^2(\Omega;C([0,T];H^{-2}))$.
\end{proof}

Having established the representation of solutions with $L^2$ initial data in terms of the stochastic flow, we now turn to initial data of negative Sobolev order. We first need to understand how the noise term in \eqref{eq:ito} acts on $H^q$.
To this end, recalling that each $\sigma_k$ is divergence free, we introduce the operators
\begin{equation*}
 \mathcal B_kv=-\nabla\cdot(\sigma_kv)=-\sigma_k\cdot\nabla v\,.
\end{equation*}
The first part of the following lemma (cf.~\cite[Lemma 2.3 and Remark 2.4]{GaleatiGrottoMaurelli2026}) provides the estimate needed to control the stochastic integral in $H^{q-1}$.

\begin{lemma}\label{lem:hs}
Let $-d/2<q\le0$. The map $v\mapsto(\mathcal B_kv)_k$ extends continuously from $\cS$ to $H^q$, with
\begin{equation}\label{eq:hs}
 \sum_k\|\mathcal B_kv\|_{H^{q-1}}^2\le C_q\|v\|_{H^q}^2\,,\qquad v\in H^q\,.
\end{equation}
Moreover, for every $v\in H^q$ and every measurable $w:\R^d\to\R$ satisfying $|w(\eta)|\lesssim\langle\eta\rangle^{2(q-1)}$,
\begin{equation}\label{eq:weight-identity}
 \sum_k\int w(\eta)\,\bigl|\widehat{\mathcal B_kv}(\eta)\bigr|^2\,\dd\eta
 =c_d\iint \frac{|P_z^\perp\xi|^2}{\langle z\rangle^{d+2}}w(\xi-z)|\widehat v(\xi)|^2\,\dd z\,\dd\xi\,.
\end{equation}
\end{lemma}

\begin{proof}
We first prove \eqref{eq:weight-identity} for $v\in\cS$ and $w\ge0$. Since $\mathcal B_kv=-\nabla\cdot(\sigma_kv)$, for every $k$ we have
\begin{equation*}
 \bigl|\widehat{\mathcal B_kv}(\eta)\bigr|^2
 =c_d^2\iint e^{-i\eta\cdot(x-y)}
 (\eta\cdot\sigma_k(x))(\eta\cdot\sigma_k(y))v(x)\overline{v(y)}\,\dd x\,\dd y\,.
\end{equation*}
By Cauchy--Schwarz and \eqref{eq:reproducing},
$\sum_k|\eta\cdot\sigma_k(x)||\eta\cdot\sigma_k(y)|\le q_0|\eta|^2$.
Since $v\in L^1$, we may therefore sum under the integral and use \eqref{eq:reproducing} to obtain
\begin{equation}\label{eq:hs-covariance}
 \sum_k\bigl|\widehat{\mathcal B_kv}(\eta)\bigr|^2
 =c_d^2\iint e^{-i\eta\cdot(x-y)}
 \bigl(\eta\cdot Q(x-y)\eta\bigr)v(x)\overline{v(y)}\,\dd x\,\dd y\,.
\end{equation}
Since $\widehat Q$ is even, the change of variables $z\mapsto-z$ gives
\begin{equation}\label{eq:fourier-covariance}
 \eta\cdot Q(x-y)\eta
 =c_d\int e^{-iz\cdot(x-y)}\frac{|P_z^\perp\eta|^2}{\langle z\rangle^{d+2}}\,\dd z\,.
\end{equation}
After substituting \eqref{eq:fourier-covariance} into \eqref{eq:hs-covariance}, we use Fubini's theorem to integrate first in $x$ and $y$, obtaining
\begin{align*}
 \sum_k\bigl|\widehat{\mathcal B_kv}(\eta)\bigr|^2
 =c_d\int \frac{|P_z^\perp\eta|^2}{\langle z\rangle^{d+2}}
 \left|c_d\int e^{-i(\eta+z)\cdot x}v(x)\,\dd x\right|^2\,\dd z
 =c_d\int \frac{|P_z^\perp\eta|^2}{\langle z\rangle^{d+2}}|\widehat v(\eta+z)|^2\,\dd z\,.
\end{align*}
We now multiply this last identity by $w(\eta)$ and integrate in $\eta$. Setting $\xi=\eta+z$ and observing that $P_z^\perp\eta=P_z^\perp\xi$ proves \eqref{eq:weight-identity} for $v\in\cS$ and $w\ge0$.

To prove \eqref{eq:hs}, we take $w=w_{q-1}$ in \eqref{eq:weight-identity}. As $|P_z^\perp\xi|\le|\xi-z|$, it suffices to show that
\begin{equation*}
 \int \frac{\langle\xi-z\rangle^{2q}}{\langle z\rangle^{d+2}}\,\dd z\lesssim_q\langle\xi\rangle^{2q}\,.
\end{equation*}
In the region $|\xi-z|\ge|\xi|/2$ we have $\langle\xi-z\rangle^{2q}\lesssim_q\langle\xi\rangle^{2q}$ since $q\le0$, and the estimate follows from the integrability of $\langle\cdot\rangle^{-d-2}$.
In the remaining region we have $|z|\ge|\xi|/2$, hence
\begin{align*}
 \int_{|\xi-z|<|\xi|/2}\frac{\langle\xi-z\rangle^{2q}}{\langle z\rangle^{d+2}}\,\dd z
 &\lesssim \langle\xi\rangle^{-d-2}\int_{|y|<|\xi|/2}\langle y\rangle^{2q}\,\dd y
 \lesssim_q\langle\xi\rangle^{2q-2}\,.
\end{align*}
This proves \eqref{eq:hs} for $v\in\cS$. Then, $v\mapsto(\mathcal B_kv)_k$ extends by density to a bounded map from $H^q$ to $\ell^2(H^{q-1})$.

Finally, for $|w|\lesssim w_{q-1}$, both sides of \eqref{eq:weight-identity} are continuous quadratic forms on $H^q$ by \eqref{eq:hs} and the preceding integral estimate, respectively. We conclude by applying \eqref{eq:weight-identity} to $w^+$ and $w^-$ and passing to the limit by density.
\end{proof}

Returning to the definition of a solution of order $q$, we can now verify that both integrals in \eqref{eq:weak} are well defined. For the stochastic integral, \eqref{eq:hs} gives
\begin{equation*}
  E\sum_k\int_0^T\|\mathcal B_k\rho_u\|_{H^{q-1}}^2\,\dd u\le C_qE\int_0^T\|\rho_u\|_{H^q}^2\,\dd u<\infty,
\end{equation*}
so the stochastic integral is a continuous square-integrable martingale with values in $H^{q-1}$. For the drift, the bound $\|\Delta\rho_u\|_{H^{q-2}}\le\|\rho_u\|_{H^q}$ and the Cauchy--Schwarz inequality give $\int_0^T\|\Delta\rho_u\|_{H^{q-2}}\,\dd u<\infty$ almost surely. Thus the drift is well defined as a Bochner integral and has continuous paths in $H^{q-2}$.

Our aim is to derive an evolution identity for the energy spectrum tested against Sobolev weights. To justify the use of It\^o's formula, we first establish the identity for smooth, compactly supported weights in frequency and later remove the cutoff.

\begin{lemma}\label{lem:energy}
Let $-d/2<q\le0$ and let $\rho$ be a solution of order $q$ on $[0,T]$. Let $w=w(u,\xi)$ be real valued, smooth in frequency and supported in a fixed frequency ball, with $w$ and $\partial_u w$ continuous on $[0,T]\times\R^d$. Then $e_t(\xi)=E\bigl[|\widehat{\rho_t}(\xi)|^2\bigr]$ is locally integrable for each $t\in[0,T]$, and
\begin{equation}\label{eq:energy}
 \int w(t,\xi)e_t(\xi)\,\dd\xi-\int w(0,\xi)|\widehat f(\xi)|^2\,\dd\xi
 =\int_0^t\!\int(\partial_u+G)w(u,\xi)\,e_u(\xi)\,\dd\xi\,\dd u\,.
\end{equation}
\end{lemma}

For $L^1\cap L^2$ data and time-independent weights, similar statements can be found in \cite[Lemma 3.1]{GaleatiGrottoMaurelli2026} and~\cite[Remark 3.5]{GaleatiLuo2025}.

\begin{proof}
We first note that, by \cref{def:weak} and \eqref{eq:hs},
\begin{equation}\label{eq:solution-maximal-bound}
 E\sup_{u\le T}\|\rho_u\|_{H^{q-2}}^2
 \lesssim_{q,T}\|f\|_{H^{q-2}}^2+E\int_0^T\|\rho_u\|_{H^q}^2\,\dd u<\infty\,,
\end{equation}
where we used the Burkholder--Davis--Gundy inequality for the stochastic integral and Cauchy--Schwarz for the drift term.
Since the Fourier transform maps $H^{q-2}$ continuously into $L^2(B_R)$ for every $R>0$, it follows that $e_t$ is locally integrable for every $t\in[0,T]$.

We next apply It\^o's formula to
\begin{equation*}
 F(u,\rho)\coloneq\int w(u,\xi)|\widehat \rho(\xi)|^2\,\dd\xi\,,\qquad (u,\rho)\in[0,T]\times H^{q-2}\,.
\end{equation*}
Under the assumptions of the lemma, we have $F\in C^{1,2}([0,T]\times H^{q-2})$ with derivatives uniformly continuous on bounded sets. Hence, we can apply the It\^o formula \cite[Theorem 4.32]{DaPratoZabczyk2014} on the Hilbert space $H^{q-2}$, obtaining
\begin{align*}
 F(t,\rho_t)-F(0,f)
 &=M_t+\int_0^t\!\int\partial_u w(u,\xi)|\widehat{\rho_u}(\xi)|^2\,\dd\xi\,\dd u
 -q_0\int_0^t\!\int|\xi|^2w(u,\xi)|\widehat{\rho_u}(\xi)|^2\,\dd\xi\,\dd u\\
 &\quad+\int_0^t\sum_k\int w(u,\eta)\bigl|\widehat{\mathcal B_k\rho_u}(\eta)\bigr|^2\,\dd\eta\,\dd u\,,
\end{align*}
where $M$ is a local martingale.

Using \eqref{eq:weight-identity}, we have the identity
\begin{equation*}
 \sum_k\int w(u,\eta)\bigl|\widehat{\mathcal B_k\rho_u}(\eta)\bigr|^2\,\dd\eta
 =c_d\iint \frac{|P_z^\perp\xi|^2}{\langle z\rangle^{d+2}}w(u,\xi-z)|\widehat{\rho_u}(\xi)|^2\,\dd z\,\dd\xi\,,
\end{equation*}
while, recalling the definition of $Q$ in \eqref{eq:intro-covariance}, we have
\begin{equation*}
 q_0|\xi|^2=\xi\cdot Q(0)\xi=c_d\int \frac{|P_z^\perp\xi|^2}{\langle z\rangle^{d+2}}\,\dd z\,.
\end{equation*}
Combining the previous two identities and recalling the definition of $G$ in \eqref{eq:gen}, we deduce
\begin{equation}\label{eq:almost-done}
 F(t,\rho_t)-F(0,f)
 =M_t+\int_0^t\!\int(\partial_u+G)w(u,\xi)|\widehat{\rho_u}(\xi)|^2\,\dd\xi\,\dd u\,.
\end{equation}
Once we show that $M$ is a martingale, \eqref{eq:energy} follows by taking expectations in \eqref{eq:almost-done} and applying Fubini's theorem. To this end, we apply \eqref{eq:weight-identity} with $|w(u,\cdot)|$ to estimate the term involving $w(u,\xi-z)$ in \eqref{eq:gen}. By compact support of $w$ and \eqref{eq:hs}, we obtain
\begin{align*}
 \int |(\partial_u+G)w(u,\xi)|\,|\widehat{\rho_u}(\xi)|^2\,\dd\xi
 \lesssim_{q,w}\|\rho_u\|_{H^q}^2+\sum_k\|\mathcal B_k\rho_u\|_{H^{q-1}}^2
 \lesssim_{q,w}\|\rho_u\|_{H^q}^2\,.
\end{align*}
Moreover, $|F(u,\rho_u)|\lesssim_{q,w}\|\rho_u\|_{H^{q-2}}^2$. Hence, by \eqref{eq:almost-done} and \eqref{eq:solution-maximal-bound},
\begin{equation*}
 E\sup_{t\le T}|M_t|
 \lesssim_{q,w}E\sup_{t\le T}\|\rho_t\|_{H^{q-2}}^2
 +E\int_0^T\|\rho_u\|_{H^q}^2\,\dd u<\infty\,,
\end{equation*}
which proves that $M$ is a martingale.
\end{proof}

We now evaluate $G$ on the Sobolev weights $w_r(\xi)=\langle\xi\rangle^{2r}$. These weights are not compactly supported, so \cref{lem:energy} does not apply to them directly and we shall establish \cref{lem:cutoff} to handle truncations. 

\begin{lemma}\label{lem:symbol}
Set
\begin{equation}\label{eq:eta-theta}
  \eta_{d,r}\coloneq 2a_d r(d+2r), \qquad \theta_{d,r}\coloneq \frac{a_d(d+2)}{1-r}.
\end{equation} 
For every compact interval $K\subset(-d/2,1)$ there is $C_K<\infty$ such that for all $\xi$,
\begin{equation}\label{eq:signed}
 \bigl|Gw_r-\eta_{d,r} w_r\log\langle\xi\rangle\bigr|
 \le C_Kw_r\,,\qquad r\in K\,.
\end{equation}
For each $0<r_*<1$ there is $C_*<\infty$ such that
\begin{equation}\label{eq:pole}
 \left|Gw_r-\eta_{d,r} w_r\log\langle\xi\rangle
               -\theta_{d,r}(w_r-1)\right|
 \le C_*(w_r-1)\,,\qquad r_*\le r<1\,.
\end{equation}
\end{lemma}

For fixed $r$, \eqref{eq:signed} identifies the leading logarithmic term of $Gw_r$ at high frequencies.
The constant $C_K$ must, however, blow up as the right endpoint of $K$ approaches $1$.
Estimate~\eqref{eq:pole} isolates the term responsible for this blow-up, which is proportional to $(1-r)^{-1}$, and bounds the remainder by a multiple of $w_r-1$ uniformly as $r\uparrow1$.

\begin{proof}
We first claim that both estimates follow by showing that
\begin{equation}\label{eq:unified-estimate}
 Gw_r(\xi)
 =\eta_{d,r} w_r(\xi)\log\langle\xi\rangle
  +\theta_{d,r}|\xi|^2w_{r-1}(\xi)
  +O\bigl(|\xi|^2w_{r-1}(\xi)\bigr)\,,
\end{equation}
for all $\xi$, uniformly in $r\in K$. In particular, this gives an asymptotic relation both as $|\xi|\to 0$ and as $|\xi|\to\infty$.
Indeed, for $r\in K$, \eqref{eq:signed} follows since $\theta_{d,r}$ is uniformly bounded and $|\xi|^2w_{r-1}(\xi)\le w_r(\xi)$. On the other hand, for $r_*\le r<1$, first observe that
\begin{equation*}
  |\xi|^2w_{r-1}(\xi)-(w_r(\xi)-1) =1-w_{r-1}(\xi),
\end{equation*}
and
\begin{equation*}
  1-w_{r-1}(\xi) \le \frac{1-r}{r_*}\bigl(w_r(\xi)-1\bigr),
\end{equation*}
since both sides vanish at zero and the derivative of one dominates the other. Hence, we deduce
\begin{align*}
 0\le|\xi|^2w_{r-1}(\xi)-(w_r(\xi)-1)\le\frac{1-r}{r_*}\bigl(w_r(\xi)-1\bigr)\,,
\end{align*}
which yields \eqref{eq:pole}.

Then, to prove \eqref{eq:unified-estimate}, we split the integral in \eqref{eq:gen} into three regions and analyse each contribution separately.
\begin{align*}
 c_d^{-1} Gw_r(\xi) =\int_{|z|\le|\xi|/2}\cdots\,\dd z
   +\int_{|\xi|/2<|z|\le2\langle\xi\rangle}\cdots\,\dd z
   +\int_{|z|>2\langle\xi\rangle}\cdots\,\dd z\,.
\end{align*}

\emph{The region $|z|\le|\xi|/2$.} The contribution coming from this region is the one responsible for the logarithmic term. More precisely, we aim to prove that
\begin{equation}\label{eq:region1}
 c_d\int_{|z|\le\frac{|\xi|}2}\frac{|P_z^\perp\xi|^2}{\langle z\rangle^{d+2}}
 \bigl(w_r(\xi-z)-w_r(\xi)\bigr)\,\dd z
 =\eta_{d,r} w_r(\xi)\log\langle\xi\rangle
  +O\bigl(|\xi|^2w_{r-1}(\xi)\bigr)\,.
\end{equation}
As a first step, we Taylor expand the difference on the left-hand side of \eqref{eq:region1}, obtaining
\begin{align*}
 w_r(\xi-z)-w_r(\xi)
 &=-\nabla w_r(\xi)\cdot z+\tfrac12 z\cdot D^2w_r(\xi)z -\tfrac12\int_0^1(1-t)^2D^3w_r(\xi-tz)[z,z,z]\,\dd t\\
 &=-\nabla w_r(\xi)\cdot z+\tfrac12 z\cdot D^2w_r(\xi)z
   +O\bigl(|z|^3\langle\xi\rangle^{2r-3}\bigr)\,.
\end{align*}
The last equality follows from the bound $|D^j w_r (\xi)| \lesssim \langle \xi \rangle^{2r-j}$, with an implicit constant uniform for $r$ in bounded sets, and the fact that $|z|\le|\xi|/2$. Then, since
\begin{equation*}
  \int_{|z|\le\frac{|\xi|}2}\frac{|P_z^\perp\xi|^2}{\langle z\rangle^{d+2}}
 |z|^3\langle\xi\rangle^{2r-3}\,\dd z 
 \le |\xi|^2 \langle\xi\rangle^{2r-3} \int_{|z|\le\frac{|\xi|}2}\frac{|z|^3}{\langle z\rangle^{d+2}}\,\dd z 
 \lesssim |\xi|^2 \langle\xi\rangle^{2r-2},
\end{equation*}
we have that the error term in the Taylor expansion contributes only to the error term in \eqref{eq:region1}. Observing that the linear term integrates to zero because of reflection symmetry, we are left to assess the contribution of the quadratic term. A direct computation shows
\begin{align*}
 z\cdot D^2w_r(\xi)z
 &=2r w_{r-1}(\xi)|z|^2
 \left(1+2(r-1)\frac{(\xi\cdot z)^2}{\langle\xi\rangle^2|z|^2}\right)\,,
\end{align*}
so we have
\begin{align}\label{eq:quadratic-term}
  \begin{split}
 &\frac{c_d}{2}\int_{|z|\le|\xi|/2}
 \frac{|P_z^\perp\xi|^2}{\langle z\rangle^{d+2}}\,
 z\cdot D^2w_r(\xi)z\,\dd z\\
 &\quad=c_d r|\xi|^2w_{r-1}(\xi)\int_{|z|\le|\xi|/2}
 \frac{|z|^2}{\langle z\rangle^{d+2}}
 \left(1-\frac{(\xi\cdot z)^2}{|\xi|^2|z|^2}\right)
 \left(1+2(r-1)\frac{(\xi\cdot z)^2}{\langle\xi\rangle^2|z|^2}\right)\,\dd z\\
 &\quad=c_d r|\xi|^2w_{r-1}(\xi)
 \int_0^{|\xi|/2}\frac{\ell^{d+1}}{\langle\ell\rangle^{d+2}}\,\dd\ell
 \int_{\mathbb S^{d-1}}(1-\sigma_1^2)
 \left(1+2(r-1)\frac{|\xi|^2}{\langle\xi\rangle^2}\sigma_1^2\right)\,\dd\sigma\,,
 \end{split}
\end{align}
where, without loss of generality due to the radial symmetry, we chose $\xi$ parallel to $e_1$ and moved to polar coordinates. Concerning the radial integral, we have
\begin{equation} \label{eq:radial-term}
 \int_0^{|\xi|/2}\frac{\ell^{d+1}}{\langle\ell\rangle^{d+2}}\,\dd\ell=\log\langle\xi\rangle+O(1)\,.
\end{equation}
This is trivial for $|\xi| \to 0$. For $|\xi|\to\infty$, first note that, as $\ell\to\infty$,
\begin{equation*}
 \frac{\ell^{d+1}}{\langle\ell\rangle^{d+2}}
 =\frac1\ell(1+\ell^{-2})^{-(d+2)/2}
 =\frac1\ell+O(\ell^{-3})\,.
\end{equation*}
Hence, for $|\xi|\ge2$,
\begin{align*}
 \int_1^{|\xi|/2}\frac{\ell^{d+1}}{\langle\ell\rangle^{d+2}}\,\dd\ell
 =\log\frac{|\xi|}{2}+O(1)\,.
\end{align*}
Since the integral over $[0,1]$ is a finite constant and
\begin{equation*}
 \log\frac{|\xi|}{2}
 =\log\langle\xi\rangle-\log 2-\tfrac12\log(1+|\xi|^{-2})
 =\log\langle\xi\rangle+O(1)\,,
\end{equation*}
the equality \eqref{eq:radial-term} is valid. On the other hand, the integral over $\mathbb S^{d-1}$ in \eqref{eq:quadratic-term} can be explicitly computed using \cref{lem:spherical-moments}. Keeping track of all the constants, we obtain
\begin{equation*}
  \frac{c_d}{2}\int_{|z|\le|\xi|/2}
 \frac{|P_z^\perp\xi|^2}{\langle z\rangle^{d+2}}\,
 z\cdot D^2w_r(\xi)z\,\dd z
 = 2a_d r|\xi|^2\langle\xi\rangle^{2r-2}
 \left(d+2+2(r-1)\frac{|\xi|^2}{\langle\xi\rangle^2}\right)
 \bigl(\log\langle\xi\rangle+O(1)\bigr)\,.
\end{equation*}
The $O(1)$ term contributes $O\bigl(|\xi|^2w_{r-1}(\xi)\bigr)$.
In the logarithmic term, since $\langle\xi\rangle^2-|\xi|^2=1$, replacing both occurrences of $|\xi|^2$ by $\langle\xi\rangle^2$ introduces an error of order $O\bigl(w_{r-1}(\xi)\log\langle\xi\rangle\bigr)$.
Since $\log\langle\xi\rangle=\tfrac12\log(1+|\xi|^2)\le\tfrac12|\xi|^2$ for all $\xi$, this error is also $O\bigl(|\xi|^2w_{r-1}(\xi)\bigr)$.
This proves \eqref{eq:region1}.

\emph{The region $|\xi|/2<|z|\le2\langle\xi\rangle$.}
We show that this region contributes a sole error term $O\bigl(|\xi|^2w_{r-1}(\xi)\bigr)$. In this region we have $\langle\xi\rangle \lesssim \langle z\rangle$, so we deduce
\begin{align*}
 \left|\int_{\frac{|\xi|}2<|z|\le2\langle\xi\rangle}\!
 \frac{|P_z^\perp\xi|^2}{\langle z\rangle^{d+2}}
 \bigl(w_r(\xi-z)-w_r(\xi)\bigr)\,\dd z\right| 
 &\lesssim |\xi|^2\langle\xi\rangle^{-d-2}
 \int_{\frac{|\xi|}2<|z|\le2\langle\xi\rangle}\!
 \bigl(w_r(\xi-z)+w_r(\xi)\bigr)\,\dd z\\
 &\lesssim |\xi|^2\langle\xi\rangle^{-d-2}
 \left( \langle\xi\rangle^d w_r(\xi) +\int_{\frac{|\xi|}2<|z|\le2\langle\xi\rangle}\!
 w_r(\xi-z)\,\dd z \right).
\end{align*}
In the same region, we also have $|\xi-z|\lesssim\langle\xi\rangle$, so we obtain
\begin{equation*}
  \int_{\frac{|\xi|}2<|z|\le2\langle\xi\rangle}
 w_r(\xi-z)\,\dd z \le \int_{|y|\lesssim\langle\xi\rangle} w_r(y)\,\dd y \lesssim \langle\xi\rangle^{d+2r}\,,
\end{equation*}
with an implicit constant that is uniform for $r$ bounded away from $-d/2$. Therefore, we have proved that
\begin{equation*}
 c_d \int_{\frac{|\xi|}2<|z|\le2\langle\xi\rangle}
 \frac{|P_z^\perp\xi|^2}{\langle z\rangle^{d+2}}
 \bigl(w_r(\xi-z)-w_r(\xi)\bigr)\,\dd z = O\bigl(|\xi|^2w_{r-1}(\xi)\bigr)
\end{equation*}

\emph{The region $|z|>2\langle\xi\rangle$.}
We show that this region gives rise to the pole at $r=1$. More precisely, we prove that
\begin{equation}\label{eq:region3}
 c_d\int_{|z|>2\langle\xi\rangle}
 \frac{|P_z^\perp\xi|^2}{\langle z\rangle^{d+2}}
 \bigl(w_r(\xi-z)-w_r(\xi)\bigr)\,\dd z=\theta_{d,r}|\xi|^2w_{r-1}(\xi)
 +O\bigl(|\xi|^2w_{r-1}(\xi)\bigr)\,.
\end{equation}
For $|z|>2\langle\xi\rangle$, we claim that
\begin{align}\label{eq:expansion1}
 w_r(\xi-z)&=|z|^{2r}+O\bigl(\langle\xi\rangle|z|^{2r-1}\bigr)\,,\\ \label{eq:expansion2}
 \langle z\rangle^{-d-2}&=|z|^{-d-2}+O\bigl(|z|^{-d-4}\bigr)\,,
\end{align}
uniformly as $r\uparrow1$. Multiplying the expansions and using
$|z|^{2r-d-4}\le\langle\xi\rangle|z|^{2r-d-3}$, we obtain
\begin{equation*}
 \frac{w_r(\xi-z)-w_r(\xi)}{\langle z\rangle^{d+2}}
 =|z|^{2r-d-2}
 +O\bigl(\langle\xi\rangle|z|^{2r-d-3}+w_r(\xi)|z|^{-d-2}\bigr)\,.
\end{equation*}
Thus the left-hand side of \eqref{eq:region3} equals $I_1+I_2$, where
\begin{align*}
 I_1&=c_d\int_{|z|>2\langle\xi\rangle}|P_z^\perp\xi|^2|z|^{2r-d-2}\,\dd z\,,\\
 I_2&=c_d\int_{|z|>2\langle\xi\rangle}|P_z^\perp\xi|^2
 O\bigl(\langle\xi\rangle|z|^{2r-d-3}+w_r(\xi)|z|^{-d-2}\bigr)\,\dd z\,.
\end{align*}
We explicitly compute the integral $I_1$. Without loss of generality, we take $\xi$ parallel to $e_1$ and move to polar coordinates, obtaining
\begin{align*}
 I_1&=c_d|\xi|^2\int_{\mathbb S^{d-1}}(1-\sigma_1^2)\,\dd\sigma
 \int_{2\langle\xi\rangle}^\infty\ell^{2r-3}\,\dd\ell =2a_d(d+2)|\xi|^2\frac{(2\langle\xi\rangle)^{2r-2}}{2(1-r)},
\end{align*}
where we used \cref{lem:spherical-moments} for the integral over the sphere. Moreover, since $2^{2r-2}=1+O(1-r)$ as $r\uparrow1$, we deduce
\begin{equation}\label{eq:I1}
 I_1=\theta_{d,r}|\xi|^2w_{r-1}(\xi)+O\bigl(|\xi|^2w_{r-1}(\xi)\bigr)\,.
\end{equation}
Concerning $I_2$, in polar coordinates we have
\begin{equation} \label{eq:I2}
 |I_2|\lesssim|\xi|^2\int_{2\langle\xi\rangle}^\infty
 \bigl(\langle\xi\rangle\ell^{2r-4}+\langle\xi\rangle^{2r}\ell^{-3}\bigr)\,\dd\ell =|\xi|^2\left(\frac{\langle\xi\rangle(2\langle\xi\rangle)^{2r-3}}{3-2r}+\frac{\langle\xi\rangle^{2r}}{2(2\langle\xi\rangle)^2}\right)
 \lesssim|\xi|^2w_{r-1}(\xi)\,,
\end{equation}
uniformly as $r\uparrow1$. In particular, \eqref{eq:I1} and \eqref{eq:I2} prove \eqref{eq:region3} provided that we justify the above claims \eqref{eq:expansion1} and \eqref{eq:expansion2}. 

To prove \eqref{eq:expansion1}, we apply the mean value theorem to $s\mapsto s^{2r}$ between $|z|$ and $\langle\xi-z\rangle$. For some $s_*$ between these two values, we have
\begin{equation*}
 w_r(\xi-z)-|z|^{2r}
 =2r s_*^{2r-1}\bigl(\langle\xi-z\rangle-|z|\bigr)\,.
\end{equation*}
We have
\begin{equation*}
 \bigl|s_*-|z|\bigr|\le\bigl|\langle\xi-z\rangle-|z|\bigr|
 \le\langle\xi\rangle<\frac{|z|}{2}\,.
\end{equation*}
Hence $|z|/2\le s_*\le 3|z|/2$, so $s_*^{2r-1}\lesssim |z|^{2r-1}$ uniformly for $-d/2<r<1$. It follows that
\begin{equation*}
 \bigl|w_r(\xi-z)-|z|^{2r}\bigr|\lesssim\langle\xi\rangle |z|^{2r-1}\,.
\end{equation*}
To prove \eqref{eq:expansion2}, we apply the mean value theorem to $s\mapsto s^{-(d+2)/2}$ between $|z|^2$ and $|z|^2+1$. For some $t_*\in(|z|^2,|z|^2+1)$, we obtain
\begin{equation*}
 \bigl|\langle z\rangle^{-d-2}-|z|^{-d-2}\bigr|
 =\frac{d+2}{2}\,t_*^{-(d+4)/2}
 \le\frac{d+2}{2}\,|z|^{-d-4}\,.
\end{equation*}
This proves \eqref{eq:region3}.
Summing the contributions from the three regions yields \eqref{eq:unified-estimate}.
\end{proof}

The energy identity in \eqref{eq:energy} requires compactly supported weights, whereas the weights needed in \cref{sec:proof} grow or decay polynomially. We therefore truncate them and need bounds on $G$ of the truncated weights which are uniform in the truncation, so that dominated convergence applies.

\begin{lemma}\label{lem:cutoff}
Fix a compact $K\subset(-d/2,1)$ and a smooth compactly supported cutoff $\chi$ equal to one near zero. Suppose $r\in K$ and $|D^jg(\xi)|\lesssim \langle\xi\rangle^{2r-j}$ for $0\le j\le2$. Then $g_N=g\chi(\cdot/N)$, $N\ge1$, satisfies
\begin{equation}\label{eq:cutoff}
 |Gg_N(\xi)|\lesssim_{K,\chi} w_r(\xi)(1+\log\langle\xi\rangle)\,,
 \qquad Gg_N(\xi)\longrightarrow Gg(\xi)\quad(N\to\infty)\,.
\end{equation}
\end{lemma}

\begin{proof}
We first note that the bounds on the derivatives of $g$ also hold for $g_N$, uniformly in $N\ge1$. Indeed, the derivatives of $\chi(\cdot/N)$ are supported where $|\xi|$ is comparable with $N$, so that
\begin{equation*}
 \bigl|D^j[\chi(\cdot/N)](\xi)\bigr|
 =N^{-j}\bigl|(D^j\chi)(\xi/N)\bigr|
 \lesssim_\chi\langle\xi\rangle^{-j}\,.
\end{equation*}
Hence, by the product rule,
\begin{equation*}
 |D^jg_N(\xi)|\lesssim_\chi\langle\xi\rangle^{2r-j}.
\end{equation*}
As in the proof of \cref{lem:symbol}, we split the integral in \eqref{eq:gen} into three regions.

\emph{The region $|z|\le|\xi|/2$.}
By Taylor's formula, we have
\begin{align*}
 g_N(\xi-z)-g_N(\xi)
 &=-\nabla g_N(\xi)\cdot z+\int_0^1(1-t)\,z\cdot D^2g_N(\xi-tz)z\,\dd t.
\end{align*}
As in the proof of the previous lemma, the linear term integrates to zero by reflection symmetry. Moreover, since $|\xi-tz|$ is comparable with $|\xi|$, we obtain
\begin{align*}
 \left|\int_{|z|\le|\xi|/2}
 \frac{|P_z^\perp\xi|^2}{\langle z\rangle^{d+2}}
 \bigl(g_N(\xi-z)-g_N(\xi)\bigr)\,\dd z\right|
 &\lesssim_\chi|\xi|^2w_{r-1}(\xi)
 \int_0^{|\xi|/2}\frac{\ell^{d+1}}{\langle\ell\rangle^{d+2}}\,\dd\ell\\
 &\lesssim_\chi|\xi|^2w_{r-1}(\xi)\bigl(1+\log\langle\xi\rangle\bigr)\,,
\end{align*}
where we first used the bound on $D^2g_N$ and then \eqref{eq:radial-term}.

\emph{The region $|\xi|/2<|z|\le2\langle\xi\rangle$.}
Here $\langle\xi\rangle\lesssim\langle z\rangle$ and $|\xi-z|\lesssim\langle\xi\rangle$. Using $|g_N|\lesssim_\chi w_r$ and changing variables to $y=\xi-z$, we deduce
\begin{align*}
 \left|\int_{|\xi|/2<|z|\le2\langle\xi\rangle}
 \frac{|P_z^\perp\xi|^2}{\langle z\rangle^{d+2}}
 \bigl(g_N(\xi-z)-g_N(\xi)\bigr)\,\dd z\right|
 &\lesssim_\chi|\xi|^2\langle\xi\rangle^{-d-2}
 \left(\int_{|y|\le3\langle\xi\rangle}w_r(y)\,\dd y
       +\langle\xi\rangle^d w_r(\xi)\right)\\
 &\lesssim_{K,\chi}|\xi|^2w_{r-1}(\xi)\,,
\end{align*}
where we used that $d+2r$ is bounded away from zero for $r\in K$.

\emph{The region $|z|>2\langle\xi\rangle$.}
In this region, $|\xi-z|$ is comparable with $|z|$, so $|g_N(\xi-z)|\lesssim_\chi\langle z\rangle ^{2r}$. In polar coordinates we obtain
\begin{align*}
 \left|\int_{|z|>2\langle\xi\rangle}
 \frac{|P_z^\perp\xi|^2}{\langle z\rangle^{d+2}}
 \bigl(g_N(\xi-z)-g_N(\xi)\bigr)\,\dd z\right|
 &\lesssim_\chi|\xi|^2\int_{2\langle\xi\rangle}^\infty
 \bigl(\ell^{2r-3}+w_r(\xi)\ell^{-3}\bigr)\,\dd\ell\\
 &\lesssim_{K,\chi}|\xi|^2w_{r-1}(\xi)\,,
\end{align*}
since $1-r$ is bounded away from zero for $r\in K$.

Summing the three contributions gives the bound in \eqref{eq:cutoff}.

Finally, since $g_N\to g$ pointwise, we have that $Gg_N(\xi)\to Gg(\xi)$ for every fixed $\xi$ by dominated convergence.
\end{proof}

\section{Proof of \texorpdfstring{\cref{thm:main}}{the main theorem}}\label{sec:proof}

Throughout this section we fix a radially nonincreasing cutoff $\chi\in C^\infty_c$ with $0\le\chi\le1$, equal to one near the origin.
We begin with uniqueness. At any fixed order $r\in(-d/2,0)$, the logarithmic term in~\eqref{eq:signed} is nonpositive, thus providing the upper bound needed for Gr\"onwall's inequality.

\begin{proposition}\label{prop:uniqueness}
Solutions in the sense of \cref{def:weak} are unique.
\end{proposition}
\begin{proof}
  Let $\rho$ denote the difference of two solutions of order $q$ with the same initial datum. We fix $p \in (-d/2,q)$ and we apply \eqref{eq:energy} with $w_{p}\chi(\cdot/N)$. The solution class guarantees that $e_t(\xi) w_q (\xi) \in L^1_{t,\xi}$. Therefore, thanks to \cref{lem:cutoff}, we can pass to the limit using the dominated convergence theorem on the right-hand side and monotone convergence on the left-hand side, obtaining
  \begin{equation*}
  E\bigl[\|\rho_t\|_{H^p}^2\bigr]=\int_0^t\!\int Gw_{p}(\xi)\,e_u(\xi)\,\dd\xi\,\dd u\,.
  \end{equation*}
  Since $p(d+2p)<0$, the estimate in \eqref{eq:signed} provides $Gw_p\le Cw_p$, giving
\begin{equation*}
 E\bigl[\|\rho_t\|_{H^p}^2\bigr]\le C\int_0^tE\bigl[\|\rho_u\|_{H^p}^2\bigr]\,\dd u\,.
\end{equation*}
Gr\"onwall's inequality concludes the proof.
\end{proof}

To obtain both bounds in~\eqref{eq:transfer}, we let the Sobolev order vary with time.
By~\eqref{eq:index-ode}, the time derivative of $w_{\Psi_t(r)}$ cancels the logarithmic term in~\eqref{eq:signed}.

\begin{proposition}\label{prop:Sobolev-evolution}
For every $r\in (-d/2,1)$ and $T>0$ there exists $C=C(d,r,T)$ such that for $0\le t\le T$ the unique solution to \eqref{eq:weak} with initial datum $f\in H^r$ satisfies
\begin{equation}\label{eq:transfer-prop}
 C^{-1}\|f\|_{H^r}^2\le E\bigl[\|U_tf\|_{H^{\Psi_t(r)}}^2\bigr]
                       \le C\|f\|_{H^r}^2\,.
\end{equation}
\end{proposition}
\begin{proof}
We first consider $f \in \cS$. Let us assume for the moment that we can apply \eqref{eq:energy} with the weight $w(t,\xi)=w_{\Psi_t(r)}(\xi)= \langle \xi \rangle ^{2\Psi_t(r)}$, i.e.\ that
\begin{equation}\label{eq:energy-moving}
 \int w_{\Psi_t(r)}(\xi)e_t(\xi)\,\dd\xi-\int w_r(\xi)|\widehat f(\xi)|^2\,\dd\xi
 =\int_0^t\!\int (\partial_u+G)w_{\Psi_u(r)}(\xi)\,e_u(\xi)\,\dd\xi\,\dd u\,.
\end{equation}
Observe that
\begin{equation*}
 \partial_t w_{\Psi_t(r)}(\xi)=2\dot \Psi_t(r)w_{\Psi_t(r)}(\xi)\log\langle\xi\rangle\,.
\end{equation*}
In particular, using \eqref{eq:signed} and the definition of $\Psi_t(r)$, we deduce that
\begin{equation}\label{eq:cancel}
     \bigl|(\partial_t+G)w_{\Psi_t(r)}\bigr|\le C_{d,r} w_{\Psi_t(r)}\,,
\end{equation}
so \eqref{eq:transfer-prop} follows by Gr\"onwall's inequality.

We now prove the validity of \eqref{eq:energy-moving}. We divide the argument into the two cases $r \in (-d/2,0)$ and $r \in (0,1)$, the case $r=0$ being trivial. We start with $r \in (-d/2,0)$. We apply \eqref{eq:energy} with $w_{\Psi_t(r)}\chi(\cdot/N)$ and we aim to pass to the limit using the dominated convergence theorem. For $t\le T$, $\Psi_t(r)$ stays in a compact subinterval of $(-d/2,0)$, so $w_{\Psi_t(r)}(1+\log\langle\xi\rangle) \lesssim 1$. Therefore, thanks to \cref{lem:cutoff} and the equality $\|e_t\|_{L^1(\R^d)}=\|f\|^2_{L^2(\R^d)}$ following from conservation of the $L^2$ norm, the passage to the limit is justified.

The proof of \eqref{eq:energy-moving} in the case $r\in (0,1)$ requires more care because norms of positive order are not controlled a priori for $t>0$. For this reason, given $M>0$ we introduce the bounded concave truncation $\varphi_M(v)=Mv/(M+v)$ defined for $v>0$. Its concavity gives
\begin{align}
 G\bigl(\varphi_M(w)\bigr)&\le\varphi_M'(w)Gw\,, \label{eq:conc1}\\
 \qquad w\varphi_M'(w)&\le\varphi_M(w)\,, \label{eq:conc2}
\end{align}
so we obtain
\begin{align} \label{eq:truncated-bound}
  \begin{split}
  (\partial_t+G)\varphi_M(w_{\Psi_t(r)}) 
  &\le \varphi_M' (w_{\Psi_t(r)}) (\partial_t+G)w_{\Psi_t(r)}\\
  &\le  C_{d,r} \varphi_M' (w_{\Psi_t(r)}) w_{\Psi_t(r)}\\
  &\le C_{d,r} \varphi_M (w_{\Psi_t(r)}),
  \end{split}
\end{align}
where we used \eqref{eq:conc1} in the first, \eqref{eq:cancel} in the second, and \eqref{eq:conc2} in the third inequality. While \eqref{eq:truncated-bound} is promising, for the sake of applying \cref{lem:energy} we need a compactly supported weight. To this end, we first note that $\varphi_M(v)-M=-M^2/(M+v)$, so that $\varphi_M(w_{\Psi_t(r)})-M$ satisfies the bounds required in \cref{lem:cutoff} at the order $-\Psi_t(r)$. Therefore, similarly to the case $r\in (-d/2, 0)$, we can first apply \cref{lem:energy} using the weight $w=(\varphi_M(w_{\Psi_t(r)})-M)\chi(\cdot/N)$, and then pass to the limit $N\to \infty$ using the dominated convergence theorem with the help of \cref{lem:cutoff} and $L^2$ conservation. In this way, we obtain
\begin{align}\label{eq:energy-moving-truncated}
  \begin{split}
    \int \left(\varphi_M(w_{\Psi_t(r)})-M\right)e_t\,&\dd\xi-\int \left( \varphi_M(w_r)-M \right)|\widehat f|^2\,\dd\xi\\
 &=\int_0^t\!\int (\partial_u+G)\left(\varphi_M(w_{\Psi_u(r)})-M\right)\,e_u\,\dd\xi\,\dd u\,.
  \end{split}
\end{align}
Moreover, by $L^2$ conservation, which on the right-hand side translates into the fact that the operator $G$ annihilates constants, we can get rid of the $M$ terms on both sides. Hence, \eqref{eq:truncated-bound} and Gr\"onwall's inequality provide
\begin{equation*}
  \int \varphi_M(w_{\Psi_t(r)})e_t\,\dd\xi \le C_{d,r,T}\int \varphi_M(w_r)|\widehat f|^2\,\dd\xi,
\end{equation*}
and as $M\to \infty$, monotone convergence implies
\begin{equation} \label{eq:positive-upper-bound}
  E\bigl[\|U_tf\|_{H^{\Psi_t(r)}}^2\bigr] \le C_{d,r,T}\|f\|_{H^r}^2\,.
\end{equation}
Finally, to establish \eqref{eq:energy-moving} for $r\in (0,1)$ so that also the lower bound in \eqref{eq:transfer-prop} is proved, we apply again the previous cutoff argument enabled by \cref{lem:cutoff}, where this time the passage to the limit by the dominated convergence theorem is guaranteed by the bound in \eqref{eq:positive-upper-bound} using $r'\in (r,1)$.

We are left to prove the statement of the proposition for a general $f \in H^r$. Let $f_n \in \cS$ be such that $f_n \to f$ in $H^r$. The upper bound in \eqref{eq:transfer-prop} implies convergence in $L^2(\Omega;H^{r\wedge 0})$ uniformly for $t\le T$. Then, we can pass to the limit in \eqref{eq:weak} thanks to \eqref{eq:hs}, obtaining the unique solution of order $r \wedge 0$ with initial datum $f$. The bounds \eqref{eq:transfer-prop} are also obtained by passing to the limit.
\end{proof}

To extend the lower bound in~\eqref{eq:transfer-prop} to data outside $H^r$, we shall apply it to $P_N f$.
Lower semicontinuity alone gives $E[\|U_t f\|_{H^s}^2]\le\liminf_{N\to\infty}E[\|U_t(P_N f)\|_{H^s}^2]$, which goes in the wrong direction for this purpose.
The next lemma gives the reverse bound for each $N$ and thus yields convergence along these truncations, even when the limit is infinite.

\begin{lemma}\label{lem:expected-norm-continuity}
  For every $r\in (-d/2,0)$, $f\in H^r$, $s\in \R$, $t\ge0$ and $N>0$, we have
  \begin{equation}\label{eq:input-projection}
  E\bigl[\|U_t f\|_{H^s}^2\bigr]\ge E\bigl[\|U_t(P_N f)\|_{H^s}^2\bigr]\,.
  \end{equation}
\end{lemma}
\begin{proof}
Fix $r,s,t$ as above. For $M>0$ consider the nonnegative quadratic form on $H^r$ given by
\begin{equation*}
 \mathcal Q_M(g)\coloneqq E\bigl[\|P_M U_t g\|_{H^s}^2\bigr]\,.
\end{equation*}
Since $\Psi_t(r)\ge r$, the upper bound in \cref{prop:Sobolev-evolution} provides
\begin{equation*}
 \mathcal Q_M(g)\le \langle M\rangle^{2(s-r)_+}E\bigl[\|U_tg\|_{H^r}^2\bigr]
 \le C_{d,r,t}\langle M\rangle^{2(s-r)_+}\|g\|_{H^r}^2\,,
\end{equation*}
showing the boundedness of $\mathcal Q_M$ on $H^r$. Hence, by the Riesz representation theorem, there exists a bounded non-negative self-adjoint operator $A_M$ on $H^r$ such that
\begin{equation*}
 \mathcal Q_M(g)=\langle A_M g,g\rangle_{H^r}\,.
\end{equation*}
Let $\tau_y$ denote the translation by $y \in \R^d$. By homogeneity of the noise, $\tau_y U_t g$ has the same law as $U_t \tau_y g$. Since $P_M$ commutes with translations and the $H^s$ norm is translation invariant, we obtain
\begin{equation*}
 \mathcal Q_M(\tau_y g)=E\bigl[\|P_M U_t\tau_y g\|_{H^s}^2\bigr]
 =E\bigl[\|\tau_y P_M U_t g\|_{H^s}^2\bigr]=\mathcal Q_M(g)\,.
\end{equation*}
Therefore, by polarisation we obtain 
\begin{equation*}
 \langle A_M\tau_y g,\tau_y h\rangle_{H^r}=\langle A_M g,h\rangle_{H^r}
 \qquad \forall\,g,h\in H^r\,.
\end{equation*}
As $\tau_y$ is unitary on $H^r$, it follows that $A_M\tau_y=\tau_y A_M$, i.e.\ $A_M$ commutes with translations.

Consider the isometry $J_r:H^r\to L^2$ induced by the Fourier multiplier $\langle \cdot \rangle^r$, which also commutes with translations. Thus $J_r A_M J_r^{-1}$ is a bounded translation-invariant operator on $L^2(\R^d)$ and hence, by the standard characterisation of such operators, a Fourier multiplier. It follows that $A_M$ is itself a Fourier multiplier and therefore commutes with $P_N$. Since $P_N$ is an orthogonal projection on $H^r$, we obtain
\begin{align*}
 \mathcal Q_M(f)
 &= \langle A_M P_N f,f\rangle_{H^r}
   +\langle A_M(I-P_N)f,f\rangle_{H^r}\\
 &= \langle A_M P_N f,P_N f\rangle_{H^r}
   +\langle A_M(I-P_N)f,(I-P_N)f\rangle_{H^r}\\
 &= \mathcal Q_M(P_N f)+\mathcal Q_M((I-P_N)f)\\
 &\ge \mathcal Q_M(P_N f)\,.
\end{align*}
Letting $M\to \infty$, we obtain the conclusion by monotone convergence.
\end{proof}

The same truncation argument reduces the endpoint claim~\eqref{eq:ceiling} to nonzero data in $H^1$, since $P_N f\in H^1$ for every $f\in\cX$.
To capture the blow-up as $r\uparrow1$, we use the refined estimate~\eqref{eq:pole} with the weight $(w_{\Psi_t(r)}-1)/(1-\Psi_t(r))$.

\begin{proposition}\label{prop:regularity-barrier}
  For every $t>0$ and nontrivial $f\in H^1$,
\begin{equation}\label{eq:ceiling-h1}
 E\bigl[\|U_tf\|_{H^{\Psi_t(1)}}^2\bigr]=\infty.
\end{equation}
\end{proposition}
\begin{proof}
We apply \eqref{eq:energy} with $w=(1-\Psi_t(r))^{-1} (w_{\Psi_t(r)}-1)$. This is justified using the same cutoff procedure used in the proof of \cref{prop:Sobolev-evolution}. More precisely, we first apply \eqref{eq:energy} with the weight $(1-\Psi_t(r))^{-1} (w_{\Psi_t(r)}-1) \chi(\cdot/N)$ as allowed by \cref{lem:energy}, and then we use the dominated convergence theorem to pass to the limit, exploiting \cref{lem:cutoff} and the dominating function available from \cref{prop:Sobolev-evolution} when $r'>r$. Hence, we obtain
\begin{equation}
 \int \frac{w_{\Psi_t(r)}-1}{1-\Psi_t(r)}e_t\,\dd\xi-\int \frac{w_r-1}{1-r}|\widehat f(\xi)|^2\,\dd\xi
 =\int_0^t\!\int(\partial_u+G)\frac{w_{\Psi_u(r)}-1}{1-\Psi_u(r)}\,e_u\,\dd\xi\,\dd u\,.
\end{equation}
Since $G$ annihilates constants, we have
\begin{equation*}
  (\partial_t+G)\frac{w_{\Psi_t(r)}-1}{1-\Psi_t(r)}
  =\frac{1}{1-\Psi_t(r)}
  \left[
    \frac{\dot\Psi_t(r)}{1-\Psi_t(r)}(w_{\Psi_t(r)}-1)
    +2\dot\Psi_t(r)w_{\Psi_t(r)}\log\langle\xi\rangle
    +G w_{\Psi_t(r)}
  \right]\,.
\end{equation*}
Recalling the definition of $\Psi_t(r)$ and the estimate in \eqref{eq:pole}, we obtain
\begin{align*}
  \left|(\partial_t+G)\frac{w_{\Psi_t(r)}-1}{1-\Psi_t(r)}\right|
  &\le \left(C_*+\frac{\bigl|\dot\Psi_t(r)+a_d (d+2)\bigr|}{1-\Psi_t(r)}\right)
    \frac{w_{\Psi_t(r)}-1}{1-\Psi_t(r)}\\
  &= \left(C_*+\frac{a_d (1-\Psi_t(r))(d+2+2\Psi_t(r))}{1-\Psi_t(r)}\right)
    \frac{w_{\Psi_t(r)}-1}{1-\Psi_t(r)}\\
  &\le C_T\frac{w_{\Psi_t(r)}-1}{1-\Psi_t(r)}\,.
\end{align*}
The bound is uniform for $1/2\le r<1$ and $0\le t\le T$, since $\Psi_t(r)\ge\Psi_T(1/2)>0$ (see \cref{lem:symbol}).
By Gr\"onwall's inequality and conservation of the $L^2$ norm, for $0\le t\le T$ we obtain
\begin{equation*}
  e^{-C_Tt}\frac{\|f\|_{H^r}^2-\|f\|_{L^2}^2}{1-r}
  \le \frac{E\bigl[\|U_t f\|_{H^{\Psi_t(r)}}^2\bigr]-\|f\|_{L^2}^2}{1-\Psi_t(r)}
  \le e^{C_Tt}\frac{\|f\|_{H^r}^2-\|f\|_{L^2}^2}{1-r}\,.
\end{equation*}
In particular, for $t>0$ we have
\begin{align*}
  E\bigl[\|U_t f\|_{H^{\Psi_t(1)}}^2\bigr]
  = \lim_{r\uparrow1}E\bigl[\|U_t f\|_{H^{\Psi_t(r)}}^2\bigr]
  \ge \lim_{r\uparrow1} e^{-C_Tt}\frac{1-\Psi_t(r)}{1-r}
    \bigl(\|f\|_{H^r}^2-\|f\|_{L^2}^2\bigr)=\infty\,,
\end{align*}
since $1-\Psi_t(1)>0$ and $\|f\|_{H^r}^2-\|f\|_{L^2}^2>0$.
\end{proof}

We can now complete the proof of \cref{thm:main}.

\begin{proof}[Proof of \cref{thm:main}]
  In the proof of \cref{prop:Sobolev-evolution} we extended $U_t$ to $\cX$ and established continuity and existence as stated in the theorem.
  Uniqueness follows from \cref{prop:uniqueness}.
  We also proved~\eqref{eq:transfer} for $f\in H^r$ in \cref{prop:Sobolev-evolution} and~\eqref{eq:ceiling} for nonzero $f\in H^1$ in \cref{prop:regularity-barrier}.
  It remains to prove the lower bound in~\eqref{eq:transfer} when $f\in\cX\setminus H^r$ and to extend~\eqref{eq:ceiling} to all nonzero $f\in\cX$.
  Both follow from \cref{lem:expected-norm-continuity}.

  For $f\in\cX$ and $r\in(-d/2,1)$, we have $P_N f\in H^r$, so \eqref{eq:input-projection} and~\eqref{eq:transfer-prop} give
  \begin{equation*}
    E\bigl[\|U_t f\|_{H^{\Psi_t(r)}}^2\bigr]\ge E\bigl[\|U_t(P_N f)\|_{H^{\Psi_t(r)}}^2\bigr] \ge C^{-1} \|P_N f\|_{H^r}^2 \uparrow C^{-1} \| f\|_{H^r}^2,
  \end{equation*}
  with the rightmost term allowed to be infinite.
  On the other hand, for $r=1$, \eqref{eq:input-projection} and~\eqref{eq:ceiling-h1} provide 
  \begin{equation*}
    E\bigl[\|U_t f\|_{H^{\Psi_t(1)}}^2\bigr]\ge E\bigl[\|U_t(P_N f)\|_{H^{\Psi_t(1)}}^2\bigr] = \infty,
  \end{equation*}
  for $N$ large enough if $f$ is not trivial.
\end{proof}

\appendix
\section{Averages on the unit sphere}

\begin{lemma}\label{lem:spherical-moments}
For $d\geq1$, we have
\begin{equation*}
 \fint_{\mathbb S^{d-1}}x_1^2\,\dd x=\frac{1}{d},
 \qquad
 \fint_{\mathbb S^{d-1}}x_1^4\,\dd x=\frac{3}{d(d+2)}.
\end{equation*}
\end{lemma}

\begin{proof}
The case $d=1$ is trivial, so we assume $d\ge 2$.
By invariance of surface measure under orthogonal transformations $Q$, for every $i=1,\ldots,d$ and $k\in\mathbb N$ we have
\begin{equation*}
 \fint_{\mathbb S^{d-1}}x_i^k\,\dd x
 =\fint_{\mathbb S^{d-1}}(Q^\top x)_i^k\,\dd x
 =\fint_{\mathbb S^{d-1}}(x\cdot Qe_i)^k\,\dd x.
\end{equation*}
Choosing $Q$ such that $Qe_1=e_j$, we immediately obtain the first identity because
\begin{equation*}
 1=\fint_{\mathbb S^{d-1}}|x|^2\,\dd x=d\fint_{\mathbb S^{d-1}}x_1^2\,\dd x.
\end{equation*}
For the second identity, first observe that
\begin{equation}\label{eq:4mom-step1}
 1=\fint_{\mathbb S^{d-1}}|x|^4\,\dd x=d\fint_{\mathbb S^{d-1}}x_1^4\,\dd x+d(d-1)\fint_{\mathbb S^{d-1}}x_1^2x_2^2\,\dd x.
\end{equation}
Then, taking $Q$ to be the rotation by $\pi/4$ in the plane spanned by $e_1$ and $e_2$, so that $Qe_1=(e_1+e_2)/\sqrt{2}$, we deduce
\begin{align}\label{eq:4mom-step2}
 \fint_{\mathbb S^{d-1}}x_1^4\,\dd x
 =\fint_{\mathbb S^{d-1}}\left(\frac{x_1+x_2}{\sqrt{2}}\right)^4\,\dd x=\frac12\fint_{\mathbb S^{d-1}}x_1^4\,\dd x
   +\frac32\fint_{\mathbb S^{d-1}}x_1^2x_2^2\,\dd x,
\end{align}
where the terms with odd powers cancel by reflection symmetry.
Rearranging \eqref{eq:4mom-step2}, we obtain 
\begin{equation*}
 \fint_{\mathbb S^{d-1}}x_1^2x_2^2\,\dd x
 =\frac13\fint_{\mathbb S^{d-1}}x_1^4\,\dd x,
\end{equation*}
and substituting it into \eqref{eq:4mom-step1} concludes the proof.
\end{proof}

\begin{abstractnote}{Acknowledgements}
The authors thank Mario Maurelli for suggesting the investigation of the critical case of Kraichnan's ensemble. M.B.\ has been supported by the ERC/EPSRC Horizon Europe Guarantee (EP/X020886/1).
M.B.\ is a member of the Gruppo Nazionale per l'Analisi Matematica, la Probabilità e le loro Applicazioni (GNAMPA) of the Istituto Nazionale di Alta Matematica (INdAM).
Both authors received access to GPT-6 from OpenAI through its ChatGPT for Academic Researchers program. F.\ G.\ received access to Claude from Anthropic through its Claude Team plan for scientists.
\end{abstractnote}

\begin{abstractnote}{AI use}
The authors began working on this problem in 2024, obtaining preliminary results on logarithmic regularization for initial data of negative Sobolev order, before setting the problem aside for an extended period.

In late 2026, they supplied GPT-6 with their original proof of the first part of \cref{lem:symbol}, initially developed using the Mellin transform technique of \cite{GaleatiGrottoMaurelli2026}. GPT-6 observed that this argument yields a progressive gain of regularity at negative Sobolev orders. This led the authors to conjecture a corresponding loss of regularity at positive Sobolev orders, which GPT-6.2 subsequently confirmed.

The authors also used GPT-6.3 and Claude Opus 5.5 to check the proofs and typesetting.
\end{abstractnote}

\bibliographystyle{amsplain-repeat}
\bibliography{references}
\end{document}